\documentclass[11pt,a4paper]{amsart}
\usepackage[T1]{fontenc}
\usepackage{lmodern}
\usepackage{amsmath,amsfonts,amsthm,amssymb}
\usepackage[numbers,sort&compress]{natbib}
\usepackage[hmargin=2.5cm,vmargin=3.5cm]{geometry}
\usepackage{microtype,needspace}
\usepackage[hidelinks]{hyperref}
\allowdisplaybreaks[2]
\newtheorem{thm}{Theorem}[section]
\newtheorem{lem}[thm]{Lemma}
\newtheorem{prop}[thm]{Proposition}
\newtheorem{rmk}[thm]{Remark}
\numberwithin{equation}{section}

\newcommand{\PP}{P^+}
\newcommand{\NN}{\mathrm N}
\newcommand{\SetT}{\mathcal T}

\newcommand{\SetI}{\mathcal I}
\newcommand{\ep}{\varepsilon}
\newcommand{\e}{\mathrm e}
\newcommand{\ord}{\mathcal O}
\newcommand{\Fbar}{\overline{\mathbb F}}
\newcommand{\floor}[1]{\lfloor #1\rfloor}
\newcommand{\calR}{\mathcal R}
\newcommand{\FF}{\mathbb F}

\begin{document}

\title[Explicit bounds for large prime factors of polynomial values]{Explicit bounds for large prime factors of values of irreducible polynomials}

\author{Youngmin Lee}

\address{Department of Mathematics, Kyonggi University,	154-42, Gwanggyosan-ro, Yeongtong-gu, Suwon-si, Gyeonggi-do, Republic of Korea}

\email{youngminlee@kyonggi.ac.kr}


\begin{abstract}
Let $F(x)\in\mathbb Z[x]$ be irreducible over $\mathbb Q$ of degree $d\ge 2$.
For a nonzero integer $m$ with $|m|>1$, let $P^+(m)$ denote the largest prime divisor of $m$.
In this paper, we prove that there exist positive constants
$\varepsilon_d$ and $c_d$, depending only on $d$, such that at least
$c_d X$ integers $n\in(X,2X]$ satisfy
\[
 P^+(F(n))>n^{1+\varepsilon_d}
\]
for all sufficiently large $X$. 
\end{abstract}
\maketitle

\section{Introduction}\label{sec:intro}

Let $F(x)\in\mathbb Z[x]$ be irreducible over $\mathbb Q$ of degree $d\ge 2$. 
A conjecture of Bunyakovsky
\cite[p.~328]{Bun} asserts that if $F$ has positive leading coefficient and no fixed prime divisor, then $F(n)$ is prime for infinitely many positive integers $n$. 
The special case $F(x)=x^2+1$ is one of the four problems on primes asserted by Landau \cite[p.~106]{Lan}.
This motivates the study of the largest prime factor of $F(n)$. 
For a nonzero integer $m$ with $|m|>1$, let $P^+(m)$ denote the largest prime divisor of $|m|$.
Tenenbaum \cite[Th\'eor\`eme~2, p.~216]{Ten} proved that
for any fixed $\varepsilon>0$ and all sufficiently large $X$,
\[
 \PP\left(\prod_{1\le n\le X}F(n)\right)
 >X\exp\left((\log X)^{2-\log 4-\varepsilon}\right).
\]
It is natural to ask whether there exists a positive constant $\varepsilon$ such that $P^+(F(n))>n^{1+\varepsilon}$ for infinitely many $n$.

In 1967, Hooley \cite{Hoo} proved that
$\PP(n^2+1)>n^{11/10}$ for infinitely many $n$.
Deshouillers and Iwaniec \cite{DI} raised the exponent
to $1.2024$. Following improvements by de la Bret`eche
and Drappeau \cite{BD} and Merikoski \cite{Mer},
Pascadi \cite{Pas} obtained the exponent $1.3$.
For further refinements, see Grimmelt and Merikoski
\cite{GM} and R.~Li \cite{RLi}.
Heath-Brown \cite{HB} obtained such a result for $x^3+2$.
Ermoshin \cite{Er} proved that for each monic
irreducible cubic polynomial $F$ there exists a constant $c>0$ such
that $P^+(F(n))>X^{1+c}$ for a positive proportion of the integers
$n\in(X,2X]$. For monic irreducible quartic polynomials, Dartyge and
Maynard \cite{DM} obtained the corresponding result when the Galois group is cyclic of order $4$ or dihedral of order $8$.

In the following theorem, we give our main result for arbitrary irreducible polynomials.

\begin{thm}\label{thm:main}
Assume that $d\geq 2$ is an integer. 
Let $F(x)\in\mathbb Z[x]$ be an irreducible polynomial over $\mathbb{Q}$ of degree $d$.
Then, we have
\begin{equation}\label{eq:main}
 \#\{X<n\le 2X:\PP(F(n))>n^{1+\ep_d}\}\ \ge\ c_d X
\end{equation}
for all sufficiently large $X$ depending only on $F$.
Here, $\ep_d$ and $c_d$ are given by
\[
 \ep_d=
 \frac{1}{8(d-1)(d(d-1)+2)!\,2^{(d^2+d+2)(d+1)}}
\left(\log\left(
 1+\frac{1}{80(d^2+d+2)\,4^{d(d-1)+2}+1}
 \right)\right)^{d(d-1)+3}
\]
and $c_d=6(d-1)\ep_d$.
\end{thm}

\begin{rmk}
Hu \cite[Theorem~1.1]{Hu} established a positive-proportion
result for each fixed irreducible polynomial of degree
at least three. 
We obtained our main result independently
of Hu \cite{Hu}, whose preprint appeared while we were revising
this paper.
In Theorem~\ref{thm:main}, both the exponent and the lower
bound for the proportion are given explicitly in terms
of the degree.

The two proofs differ in several respects. For instance,
Hu \cite[Sections~7--8]{Hu} uses Bourgain's sum--product
estimate, whereas we apply the Bombieri--Weil bound.
\end{rmk}

\subsection{Organization of this paper}

The remainder of this paper is organized as follows.
In Section~\ref{sec:mean}, we state an asymptotic formula for
the average number of certain divisors of $F(n)$ and the
exponential sum estimate needed to establish this formula.
In Section~\ref{sec:fourier}, we parametrize the roots of $F$
modulo primes and prove Lemma~\ref{lem:fourier} using repeated
differencing and the Bombieri--Weil bound.
In Section~\ref{sec:proof}, we prove Proposition~\ref{prop:mean}
using Lemma~\ref{lem:fourier} and then deduce
Theorem~\ref{thm:main}.

\subsection*{Acknowledgments.} 
The author was supported by the National Research Foundation of Korea
(NRF) grant funded by the Korea government (MSIT) (RS-2026-25472528).

\subsection*{AI disclosure}

The proof presented in this paper is based on an initial version proposed by OpenAI's GPT-6.3 Astra. The author also used this tool in drafting and revising the manuscript.
The author subsequently worked through and revised the proof, and refined both the organization and the exposition of the manuscript. 
The author takes full responsibility for the contents of this paper.

\subsection*{Formal verification}

The proof of Theorem~\ref{thm:main}, including all the
intermediate propositions and lemmas, has been formally
verified in Lean~4 using Mathlib.
All proofs have been checked by the Lean kernel without
the use of \texttt{sorry} or any additional axioms beyond
the standard axioms of Lean.
The entire Lean formalization was carried out using
OpenAI's GPT-6.3 Astra.
The complete Lean source code, verification logs, and
instructions for independently reproducing the verification
are publicly available at
\begin{center}
\url{https://github.com/youngminlee03-creator/PrimeFactors-Lean}.
\end{center}

\section{Divisors of polynomial values}\label{sec:mean}

In this section we state the main ingredient in the proof of Theorem~\ref{thm:main}, an asymptotic formula for the average number of certain divisors of $F(n)$. 
We also state the exponential sum estimate needed to establish this formula.

Let $F(x)\in \mathbb{Z}[x]$ be an irreducible polynomial of degree $d$. 
Let 
\[
 \delta=\frac{1}{80(d^2+d+2)\,4^{d(d-1)+2}}.
\]
The following proposition is the main ingredient in the proof of Theorem~\ref{thm:main}.

\begin{prop}\label{prop:mean}
Let $p$ run over the primes satisfying
\[
 X^{\frac{2d(1+\delta)}{d^2+d+2}}
 \le p<X^{\frac{2d(1+2\delta)}{d^2+d+2}},
\]
and let $Q$ run over the products of $2\binom d2+2$
distinct primes $\ell$ satisfying
\[
 X^{\frac{1+\delta}{d^2+d+2}}
 \le \ell<X^{\frac{1+2\delta}{d^2+d+2}}.
\]
Then, we have
\begin{equation}\label{eq:mean}
 \sum_{X<n\le 2X}\ \sum_{\substack{p,Q\\ pQ\mid F(n)}}1
 =\frac{X}{(d(d-1)+2)!}
 \left(\log\frac{1+2\delta}{1+\delta}\right)^{d(d-1)+3}
 +o_F(X)
\end{equation}
as $X\to \infty$.
\end{prop}
Note that 
\begin{equation}\label{eq:size}
 X^{1+\delta}\le pQ<X^{1+2\delta}.
\end{equation}
The proof of Proposition~\ref{prop:mean} relies on an exponential
sum estimate over the roots of $F$ modulo $pQ$.
For a positive integer $m$, let $\calR(m):=\{r\in \{0,\dots, m-1\}:F(r)\equiv0\pmod m\}$
and $\rho(m)=\#\calR(m)$. By the Chinese remainder theorem, $\rho$
is multiplicative and each pair $(r_p,r_Q)\in\calR(p)\times\calR(Q)$
determines a unique integer $0\le\nu<pQ$ satisfying
\[
 \nu\equiv r_p\pmod p,\qquad \nu\equiv r_Q\pmod Q.
\]
Since $pQ>2X$ for large $X$ by \eqref{eq:size}, the contribution
of $p,Q$ to \eqref{eq:mean} is the number of pairs $(r_p,r_Q)$
for which
\[
 \frac{\nu}{pQ}\in\left(\frac{X}{pQ},\frac{2X}{pQ}\right].
\]
We partition the ranges of $p$ and $Q$ into intervals of ratio $1+1/\log X$, truncating the last intervals if necessary.
For each such rectangle, let $B^d$ and $Y$ denote the
lower endpoints of the intervals for $p$ and $Q$, respectively.
Note that the parameters $B$ and $Y$ depend on the choice of rectangle.  
Thus, for each $(p,Q)$ in this rectangle, we have
\[
 B^d\le p<(1+1/\log X)B^d,\qquad
 Y\le Q<(1+1/\log X)Y.
\]

Let $\e(x)=\exp(2\pi i x)$. 
In the following lemma, we provide the exponential sum
estimate needed for the proof of Proposition~\ref{prop:mean}.

\begin{lem}\label{lem:fourier}
Let $(p,Q)$ range over a fixed rectangle of the partition.
Then, for every integer $h$ satisfying
$1\le h\le B^{4(d^2+d+2)\delta}$, we have
\begin{equation}\label{eq:fourier}
 \left|\sum_{p,Q}\ \sum_{r_p\in\calR(p),\,r_Q\in\calR(Q)}
 \e\left(\frac{h\nu}{pQ}\right)\right|
 \ll_F B^{d-4(d^2+d+2)\delta}Y .
\end{equation}
\end{lem}

\section{Proof of Lemma~\ref{lem:fourier}}\label{sec:fourier}

In this section, we prove Lemma ~\ref{lem:fourier}.
Fix one of the rectangles defined in Section~\ref{sec:mean} and take $X$ sufficiently large in terms of $F$.
Replacing $F$ by $-F$ if necessary, we may assume that its leading
coefficient $a$ is positive. Then $G(x)=a^{d-1}F(x/a)$ is monic
in $\mathbb Z[x]$ and irreducible over $\mathbb Q$.
Let $\theta$ be a root of $G$, $K=\mathbb Q(\theta)$ and
$\ord=\mathbb Z[\theta]$. For $u\in\ord$, let 
\[
 m_u(T)=\NN_{K/\mathbb Q}(T+u)\in\mathbb Z[T].
\]
The following lemma gives a norm identity for a prime $p$ and $r_p$.

\begin{lem}\label{lem:param}
Let $p$ be a prime in the prescribed range and let $r_p\in\calR(p)$.
Then there exist integers $t,j$, an element
$u=\sum_{i=1}^{d-1}v_i\theta^i\in\ord$,
a positive integer $D$ and a polynomial $g\in\mathbb Z[T]$
of degree less than $d$ such that
\begin{equation}\label{eq:norm}
 m_u(t)=jp,\qquad |t|,|v_i|\le 2B,\qquad 0<|j|\ll_F 1,
\end{equation}
and
\begin{equation}\label{eq:g}
 g(u)=D\theta,\qquad g(-t)\equiv aDr_p\pmod p,\qquad
 D+|g(-t)|\ll_F B^{\binom d2}.
\end{equation}
These choices can be made independently of $Q$, with $D$ and $g$ depending only on $u$.
\end{lem}

\begin{proof}
Since $G(ar_p)=a^{d-1}F(r_p)\equiv0\pmod p$, evaluation at $ar_p$
induces a ring homomorphism $\ord\to\FF_p$.
Note that the elements
\[
 \sum_{i=0}^{d-1}c_i\theta^i,\qquad
 c_i\in\{0,1,\ldots,\floor{2B}\},
\]
are distinct.
Since $(\floor{2B}+1)^d>(2B)^d>p$, two of them have the same image in $\FF_p$. 
Fix two such elements independently of $Q$ and write
their difference as $t+u$, where $u=\sum_{i=1}^{d-1}v_i\theta^i$.
Then $t+u\ne0$, $|t|,|v_i|\le 2B$ and
\begin{equation}\label{eq:short}
 t+\sum_{i=1}^{d-1}v_i(ar_p)^i\equiv0\pmod p.
\end{equation}

Multiplication by $t+u$ on $\ord/p\ord$ has image in the kernel of the induced map to $\FF_p$. 
Then, we have $p\mid m_u(t)$. 
Moreover, we get
\[
 0<|m_u(t)|=\prod_{\sigma:K\hookrightarrow\mathbb C}
        |t+\sigma(u)|\ll_F B^d\le p.
\]
Thus $j:=m_u(t)/p$ is a nonzero integer satisfying
$|j|\ll_F 1$, which proves \eqref{eq:norm}.

Since $p>|j|$ for large $X$, it follows that 
\[1=v_p(m_u(t))=[K:\mathbb Q(u)]\,v_p\!\left(\NN_{\mathbb Q(u)/\mathbb Q}(t+u)\right).
\]
This implies that $\mathbb{Q}(u)=K$.
Let $M\in M_d(\mathbb Z)$ be the matrix satisfying
\[
 (1,u,\ldots,u^{d-1})
 =(1,\theta,\ldots,\theta^{d-1})M,
\]
and let $D=|\det M|$.
Then, we have $D>0$.
Since the column corresponding to $u^i$ has entries $O_F(B^i)$, it follows that
\[
 D\ll_F B^{0+1+\cdots+(d-1)}=B^{\binom d2}.
\]
Let $g(T)=\sum_{i=0}^{d-1}g_iT^i\in\mathbb Q[T]$ be the unique polynomial of degree less than $d$ satisfying $g(u)=D\theta$.
Since $D=|\det M|$, by Cramer's rule we obtain that $g_i$ is the $(2,i+1)$-cofactor of $M$ up to sign. Thus, $g\in\mathbb Z[T]$ and
\[
 |g_i|\ll_F\prod_{\substack{0\le b<d\\b\ne i}}B^b
 =B^{\binom d2-i}.
\]
Since $|t|\le 2B$, we obtain
\[
 |g(-t)|
 \le\sum_{i=0}^{d-1}|g_i|\,|t|^i
 \ll_F\sum_{i=0}^{d-1}B^{\binom d2-i}B^i
 \ll_F B^{\binom d2}.
\]
Applying the homomorphism $\theta\mapsto ar_p$ to
$g(u)=D\theta$ and using \eqref{eq:short}, we obtain
\[
 g(-t)\equiv
 g\left(\sum_{i=1}^{d-1}v_i(ar_p)^i\right)
 \equiv aDr_p\pmod p.
\]
Therefore, we have $g(-t)\equiv aDr_p\pmod{p}$.
\end{proof}
For each $p$ and $r_p\in\calR(p)$ fix $t,u,j,D,g$ as in the proof
of Lemma~\ref{lem:param}, independently of $Q$.
Fix an integer $1\le h\le B^{4(d^2+d+2)\delta}$ and let
$\SetI=[-2B,2B]\cap\mathbb Z$.
For $b\ge1$ and $x\in\mathbb Z/b\mathbb Z$, let $\e_b(x)=\e(x/b)$.
In congruences modulo $b$ and in the arguments of $\e_b$,
division by an integer coprime to $b$ denotes multiplication
by its inverse modulo $b$.
For $(Q,aD)=1$ and $r\in\calR(Q)$, we define
\begin{equation}\label{eq:V}
 V_{Q,r}(t)=
 \begin{cases}
 \displaystyle \e_Q\!\left(\frac{hj(aDr-g(-t))}{aD\,m_u(t)}\right),
     &(m_u(t),Q)=1,\\
 0,&(m_u(t),Q)>1
 \end{cases}
\end{equation}

In the following lemma we replace the sum over $(p,r_p)$ by a sum
over $t\in\SetI$ for each fixed $(u,j)$. The weight $A_s(t)$
depends on $Q$ only through its residue class $s$ modulo $aD$.

\begin{lem}\label{lem:separate}
There exist weights $A_s(t)$ depending on $(u,j)$ and satisfying
$|A_s(t)|\le 1$ such that
\begin{equation}\label{eq:class}
\begin{aligned}
 \sum_{p,Q}\ \sum_{\nu\in\calR(pQ)}
       \e\left(\frac{h\nu}{pQ}\right)
 &=\sum_{u,j}\ \sum_{\substack{s\bmod aD\\(s,aD)=1}}
   \sum_{t\in\SetI} A_s(t)
   \sum_{\substack{Q\equiv s\pmod{aD}\\r\in\calR(Q)}} V_{Q,r}(t)+O_F(B^{d-0.48}Y).
\end{aligned}
\end{equation}
Moreover, $A_s(t)=0$ unless $m_u(t)/j$ is prime.
\end{lem}

\begin{proof}
By Proposition~\ref{prop:mean} and the definitions of $B$ and $Y$,
we have
\[
 X^{\frac{1+\delta}{d^2+d+2}}
 \le B^{1/2}, Y^{1/(d(d-1)+2)}, \ell
 <X^{\frac{1+2\delta}{d^2+d+2}}
\]
for every prime divisor $\ell$ of $Q$. 
Hence, we get
\[
 \frac{2\log\ell}{\log B},\quad
 \frac{\log Y}{(\binom d2+1)\log B}
 \in\left[\frac{1+\delta}{1+2\delta},
          \frac{1+2\delta}{1+\delta}\right]
 \subset(1-\delta,1+\delta).
\]
Since $(d(d-1)+2)\delta<1$, it follows that
\[
 \frac{\log Y}{\log B}
 >\left(\binom d2+1\right)(1-\delta)
 =\binom d2+1-\frac{d(d-1)+2}{2}\delta
 >\binom d2+\frac12.
\]
Using $\delta<0.04$ and \eqref{eq:g}, we obtain
\begin{equation}\label{eq:scales}
 B^{0.48}<\ell<B^{0.52},\qquad
 \frac{aD}{Y}\ll_F B^{-1/2},\qquad
 X^{1+\delta}\le B^dY<X^{1+2\delta}.
\end{equation}

By the Chinese remainder theorem, each $\nu\in\calR(pQ)$ corresponds
to a unique pair $(r_p,r)\in\calR(p)\times\calR(Q)$.
We first estimate the contribution of the terms for which
$p\mid aD$ or $(Q,aD)>1$.
By \eqref{eq:norm}, there are $O_F(B^{d-1})$ distinct pairs $(u,j)$.
For each $u$, \eqref{eq:g} gives
\[
 \#\{\ell>B^{0.48}:\ell\text{ prime},\ \ell\mid aD\}
 \le\frac{\log(aD)}{0.48\log B}\ll_F1.
\]
Since $p\ge B^d$ and $\rho(p)\le d$, there are only $O_F(B^{d-1})$ pairs
$(p,r_p)$ satisfying $p\mid aD$. 
For each pair $(p,r_p)$ with $p\nmid aD$, we have
\[
 \#\{Q:(Q,aD)>1\}
 \le\sum_{\substack{\ell\mid aD,\ \ell\ \mathrm{prime}\\\ell>B^{0.48}}}
       \left\lfloor\frac{2Y}{\ell}\right\rfloor
 \ll_F YB^{-0.48}.
\]
Since $p<2B^d$, $Q<2Y$, $\rho(p)\le d$ and
$\rho(Q)\le d^{d(d-1)+2}$, the contribution of these
two cases is
\[
 O_F\!\left(B^{d-1}Y+B^dYB^{-0.48}\right)
 =O_F(B^{d-0.48}Y).
\]
It remains to consider the case $(pQ,aD)=1$.
If $p\nmid aD$, then \eqref{eq:norm} and \eqref{eq:g} give $p=\frac{m_u(t)}{j}$ and 
\[
 r_p\equiv\frac{g(-t)}{aD}\pmod p.
\]
Since $D$ and $g$ depend only on $u$, the map
$(p,r_p)\mapsto(u,j,t)$ is injective.
For fixed $(u,j)$, let $\SetT$ be the set of all $t\in\SetI$
for which $(u,j,t)$ was chosen for some $(p,r_p)$ with
$p\nmid aD$.
By construction, $\SetT$ is independent of $Q$.

For each reduced residue class $s$ modulo $aD$, let
\[
 A_s(t)=
 \begin{cases}
 \displaystyle \e_{aD}\!\left(-\frac{h g(-t)}{sp}\right),
       &t\in\SetT,\\
 0,&t\notin\SetT.
 \end{cases}
\]
Let $t\in\SetT$, $Q\equiv s\pmod{aD}$ and $r\in\calR(Q)$.
Choose $0\le\nu<pQ$ with $\nu\equiv r_p\pmod p$ and
$\nu\equiv r\pmod Q$. 
Since $aD\nu\equiv g(-t)\pmod p$, we define $w=\frac{aD\nu-g(-t)}p\in\mathbb Z$. 
Then, we obtain that
\[
 w\equiv-\frac{g(-t)}p\pmod{aD},\qquad
 w\equiv\frac{aDr-g(-t)}p\pmod Q
\]
and that 
\begin{equation}\label{eq:crt}
 \e\left(\frac{h\nu}{pQ}\right)
 =\e\left(\frac{h g(-t)}{aDpQ}\right)\e_{aDQ}(hw).
\end{equation}
Since $p\nmid Q$, $0<|j|\ll_F1$ and every prime divisor of $Q$
exceeds $B^{0.48}$, we have $(m_u(t),Q)=(jp,Q)=1$.
Thus, $p^{-1}\equiv j/m_u(t)\pmod Q$.
By the Chinese remainder theorem, we have
\[
 \begin{aligned}
 \e_{aDQ}(hw)
 &=\e_{aD}\!\left(\frac{hw}{Q}\right)
   \e_Q\!\left(\frac{hw}{aD}\right)\\
 &=\e_{aD}\!\left(-\frac{h g(-t)}{sp}\right)
   \e_Q\!\left(\frac{h(aDr-g(-t))}{aDp}\right)\\
 &=A_s(t)\e_Q\!\left(\frac{hj(aDr-g(-t))}{aD\,m_u(t)}\right)
 =A_s(t)V_{Q,r}(t).
 \end{aligned}
\]

By \eqref{eq:g} and \eqref{eq:scales}, we obtain
\[
 \left|\e\left(\frac{h g(-t)}{aDpQ}\right)-1\right|
 \ll \frac{h|g(-t)|}{aDpQ}
 \ll_F \frac{B^{4(d^2+d+2)\delta+\binom d2}}{B^dY}
 \le B^{4(d^2+d+2)\delta-d-1/2}.
\]
It follows from \eqref{eq:crt} that
\[
 \e\left(\frac{h\nu}{pQ}\right)
 =A_s(t)V_{Q,r}(t)
 +O_F\left(B^{4(d^2+d+2)\delta-d-1/2}\right).
\]
Since there are $O_F(B^dY)$ terms and
$4(d^2+d+2)\delta<1/4$, we have
\[
\begin{aligned}
 \sum_{p,Q}\sum_{\substack{\nu\in\calR(pQ)\\(pQ,aD)=1}}
 \left|\e\left(\frac{h\nu}{pQ}\right)-A_s(t)V_{Q,r}(t)\right| &\ll_{F} B^{4(d^2+d+2)\delta-d-1/2}
 \sum_{p,Q}\rho(pQ)\\
 &\ll_F B^{4(d^2+d+2)\delta-1/2}Y\\
 &\ll_F B^{-1/4}Y.
\end{aligned}
\]
Since $A_s(t)=0$ for $t\notin\SetT$, we have
\[
\begin{aligned}
 \sum_{p,Q}
 \sum_{\substack{\nu\in\calR(pQ)\\(pQ,aD)=1}}
 \e\left(\frac{h\nu}{pQ}\right)
 &=
 \sum_{u,j}\sum_{t\in\SetT}
 \sum_{\substack{s\bmod aD\\(s,aD)=1}}
 A_s(t)
 \sum_{\substack{Q\equiv s\pmod{aD}\\r\in\calR(Q)}}
 V_{Q,r}(t)
 +O_F(B^{-1/4}Y)\\
 &=
 \sum_{u,j}
 \sum_{\substack{s\bmod aD\\(s,aD)=1}}
 \sum_{t\in\SetI} A_s(t)
 \sum_{\substack{Q\equiv s\pmod{aD}\\r\in\calR(Q)}}
 V_{Q,r}(t)
 +O_F(B^{-1/4}Y).
\end{aligned}
\]

Together with the bound $O_F(B^{d-0.48}Y)$ for the terms
with $(pQ,aD)>1$, we obtain \eqref{eq:class}.
\end{proof}
Applying the Cauchy--Schwarz inequality to the sum over $t$
in \eqref{eq:class} and expanding the square leads to sums
of the form
\[
 \sum_{t\in\SetI} V_{Q,r}(t)\overline{V_{Q',r'}(t)}.
\]
Fix $(u,j)$ in \eqref{eq:class}, distinct $Q,Q'$ with
$(QQ',aD)=1$, and $r\in\calR(Q)$, $r'\in\calR(Q')$.

By \eqref{eq:V} and the Chinese remainder theorem, we have
\[
 V_{Q,r}(t)
 =\prod_{\substack{\ell\mid Q\\\ell\text{ prime}}}
 \e_\ell\left(
 \frac{hj(aDr-g(-t))}{aD(Q/\ell)m_u(t)}
 \right),
\]
where the factor at $\ell$ is taken to be $0$ if $\ell\mid m_u(t)$.

Since $Q$ and $Q'$ are squarefree with the same number of
prime factors, there exists a prime $\ell\mid Q$ such that
$\ell\nmid Q'$.
Let $\ell_1,\ldots,\ell_k$ be the other prime divisors of
$\operatorname{lcm}(Q,Q')$.
Then, we have $k\le 2d(d-1)+3$.
Combining the factors with the same modulus, we obtain
\[
 V_{Q,r}(t)\overline{V_{Q',r'}(t)}
 =W(t)\prod_{i=1}^k W_i(t),
\]
where $W_i$ is periodic modulo $\ell_i$ and $|W_i(t)|\le1$.
Since $\ell\nmid Q'$, we have
\[
 W(t)=
 \begin{cases}
 \e_\ell(R(t)),&\ell\nmid m_u(t),\\
 0,&\ell\mid m_u(t),
 \end{cases}
\]
where
\begin{equation}\label{eq:local}
 R(T)=\frac{hj}{aD(Q/\ell)}
 \frac{aDr-g(-T)}{m_u(T)}\in \FF_{\ell}(T).
\end{equation}
Note that $\ell\nmid aD(Q/\ell)$ and $0<|j|\ll_F1$.
Moreover, $1\le h\le B^{4(d^2+d+2)\delta}<\ell$
by \eqref{eq:scales}. Hence the coefficient
$hj/(aD(Q/\ell))$ is nonzero in $\FF_\ell$.

Let $H=\floor{B^{1/10}}$.
For $v\in\mathbb Z$ and $V\colon\mathbb Z\to\mathbb C$, define
\[
 \Delta_v V(t)=V(t+v)\overline{V(t)}.
\]
For $\boldsymbol a=(a_1,\ldots,a_k)
\in[1,H]^k\cap\mathbb Z^k$, put
\[
 v_E=\sum_{i\in E}a_i\ell_i
 \qquad(E\subseteq\{1,\ldots,k\}).
\]
In the following lemma, we estimate complete exponential
sums modulo $\ell$ obtained by applying the difference
operators $\Delta_{a_1\ell_1},\ldots,\Delta_{a_k\ell_k}$
successively to $W$.

\begin{lem}\label{lem:complete}
For every $\boldsymbol a\in[1,H]^k\cap\mathbb Z^k$ we have
\[
 \left|\sum_{t\bmod\ell}
 \Delta_{a_1\ell_1}\cdots\Delta_{a_k\ell_k}W(t)\right|
 \le \big(2(d-1)2^k-2\big)\sqrt\ell+1+d\cdot 2^k.
\]
\end{lem}

\begin{proof}
For sufficiently large $X$, we have
$\ell\nmid\operatorname{disc}(G)$.
Since $G(ar)=a^{d-1}F(r)\equiv0\pmod\ell$, let
$\theta_1,\ldots,\theta_d$ be the distinct roots of $G$
in $\Fbar_\ell$ with $\theta_1=ar$.
For each $1\le i\le d$, let
\[
 u_i=\sum_{b=1}^{d-1}v_b\theta_i^b.
\]
Then, we obtain
\[
\begin{aligned}
 m_u(T)
 &=\operatorname{Res}_x\left(
 G(x),T+\sum_{b=1}^{d-1}v_bx^b\right)=\prod_{i=1}^d(T+u_i).
\end{aligned}
\]
Here, $\operatorname{Res}_x(A,B)$ denotes the resultant of $A$ and $B$ with respect to $x$.
Since $g(u_i)=D\theta_i$ by \eqref{eq:g} and $\ell\nmid D$,
it follows that $u_i$ are distinct. 
Moreover, we obtain that $i=1$ if and only if $aDr-g(u_i)=0$. 
Hence, we have
\[\gcd(aDr-g(-T),m_u(T))=T+u_1.\]
It follows from \eqref{eq:local} that $R$ has exactly
$d-1$ simple poles and vanishes at infinity since $\deg g<d$.

Let
\[
 R_{\boldsymbol a}(T)=
 \sum_{E\subseteq\{1,\ldots,k\}}
 (-1)^{k-|E|}R(T+v_E).
\]
By the definition of $\Delta_v$, we have
\[
 \Delta_{a_1\ell_1}\cdots\Delta_{a_k\ell_k}W(t)
 =
 \begin{cases}
 \e_\ell(R_{\boldsymbol a}(t)),
 &\ell\nmid m_u(t+v_E)\text{ for every }E,\\
 0,&\text{otherwise}.
 \end{cases}
\]
We claim that $R_{\boldsymbol a}$ has at least one and at most
$(d-1)2^k$ poles, all of which are simple.
Consider the first difference
\[
 R(T+a_1\ell_1)-R(T).
\]
Since $1\le a_1\le H<\ell$ and $\ell_1\ne\ell$, every orbit
of the translation $T\mapsto T+a_1\ell_1$ in $\Fbar_\ell$
has size $\ell$.
As $R$ has exactly $d-1<\ell$ poles, its set of poles
cannot be invariant under this translation.
Hence at least one pole of $R(T)$ is not a pole of
$R(T+a_1\ell_1)$.
Thus, the first difference has at least one and at most
$2(d-1)$ poles, all of which are simple.
Since $a_i\ell_i\not\equiv0\pmod\ell$ for every $i$ and
$(d-1)2^k<\ell$ for sufficiently large $X$, the claim
follows by induction.

Every pole of $U^\ell-U$ with $U\in\Fbar_\ell(T)$ has order
divisible by $\ell$.
Hence, $R_{\boldsymbol a}$ cannot be of this form.
Moreover, $R_{\boldsymbol a}$ vanishes at infinity.
Since all poles of $R_{\boldsymbol a}$ are simple, it follows that its reduced denominator is squarefree of degree at most $(d-1)2^k$.
Moreover, the numerator has smaller degree than the denominator
since $R_{\boldsymbol a}$ vanishes at infinity.

Since $\deg m_u=d$, we have
\[
 \#\{t\bmod\ell:\ell\mid m_u(t+v_E)
       \text{ for some }E\}
 \le \sum_{E\subseteq\{1,\ldots,k\}}d
 =d2^k.
\]
Thus, by the Bombieri--Weil bound \cite[Lemma~1, p.~270]{BW}, we obtain
\[
\begin{aligned}
 \left|\sum_{t\bmod\ell}
 \Delta_{a_1\ell_1}\cdots\Delta_{a_k\ell_k}W(t)\right|&\le
 \left|\sum_{\substack{t\bmod\ell\\
 R_{\boldsymbol a}\text{ regular at }t}}
 \e_\ell(R_{\boldsymbol a}(t))\right|+d2^k\\
 &\le
 \big(2(d-1)2^k-2\big)\sqrt{\ell}+1+d2^k.
\end{aligned}
\]
\end{proof}

In the following lemma, we give a bound the correlation over $\SetI$ by using Lemma ~\ref{lem:complete}.

\begin{lem}\label{lem:corr}
Fix $(u,j)$ as in \eqref{eq:class}.
Suppose that $Q$ and $Q'$ are distinct and $(QQ',aD)=1$.
Then for any $r\in\calR(Q)$ and $r'\in\calR(Q')$, we have
\begin{equation}\label{eq:corr}
 \left|\sum_{t\in\SetI}
 V_{Q,r}(t)\overline{V_{Q',r'}(t)}\right|
 \ll_d B^{1-16(d^2+d+2)\delta}.
\end{equation}
\end{lem}

\begin{proof}
We follow the differencing argument of Heath-Brown
\cite[\S9, (9.2)]{HB}.
Let $J\subseteq\SetI$ be an interval of integers.
For $1\le i\le k$, let $U,V\colon\mathbb Z\to\mathbb C$
satisfy
\[
 |U(t)|,|V(t)|\le1,\qquad U(t+\ell_i)=U(t).
\]
By the periodicity of $U$, we have
\[
 H\sum_{t\in J}U(t)V(t)
 =\sum_{t\in\mathbb Z}U(t)
 \sum_{\substack{1\le b\le H\\t+b\ell_i\in J}}
 V(t+b\ell_i).
\]
Since $H\ell_i<B^{0.62}$ by \eqref{eq:scales}, we have
\[
 \#\{t\in\mathbb Z:t+b\ell_i\in J
 \text{ for some }1\le b\le H\}
 \le |J|+H\ell_i\ll B.
\]
By the Cauchy--Schwarz inequality, we obtain
\[
\begin{aligned}
 H^2\left|\sum_{t\in J}U(t)V(t)\right|^2&\ll B\sum_{t\in\mathbb Z}
 \left|\sum_{\substack{1\le b\le H\\t+b\ell_i\in J}}
 V(t+b\ell_i)\right|^2\\
 &\quad\ll B^2H+
 B\sum_{a_i=1}^{H-1}(H-a_i)
 \left|\sum_{\substack{t\in J\\t+a_i\ell_i\in J}}
 \Delta_{a_i\ell_i}V(t)\right|.
\end{aligned}
\]
In the last inequality, the diagonal terms contribute
$O(B^2H)$, and for $1\le c<b\le H$ we used
\[
 V(t+b\ell_i)\overline{V(t+c\ell_i)}
 =\Delta_{(b-c)\ell_i}V(t+c\ell_i)
\]
and
\[
 \#\{(b,c):1\le c<b\le H,\ b-c=a_i\}=H-a_i.
\]
Dividing by $B^2H^2$, we obtain
\begin{equation}\label{eq:differencing}
 \left|\frac1B\sum_{t\in J}U(t)V(t)\right|^2
 \ll \frac1H+
 \max_{1\le a_i\le H}
 \left|\frac1B\sum_{\substack{t\in J\\t+a_i\ell_i\in J}}
 \Delta_{a_i\ell_i}V(t)\right|.
\end{equation}

Recall that
\[
 V_{Q,r}(t)\overline{V_{Q',r'}(t)}
 =W(t)\prod_{i=1}^k W_i(t).
\]
We apply \eqref{eq:differencing} successively for $i=1,\ldots,k$.
For $i=1$, we take
\[
 U(t)=W_1(t),\qquad
 V(t)=W(t)\prod_{b=2}^k W_b(t).
\]
Since
\[
 \Delta_v(UV)=(\Delta_v U)(\Delta_v V),
 \qquad
 \Delta_v\Delta_w V=\Delta_w\Delta_v V,
\]
at the $i$th step we take
\[
\begin{aligned}
 U(t)&=\Delta_{a_1\ell_1}\cdots
       \Delta_{a_{i-1}\ell_{i-1}}W_i(t),\\
 V(t)&=\Delta_{a_1\ell_1}\cdots
       \Delta_{a_{i-1}\ell_{i-1}}
       \left(W(t)\prod_{b=i+1}^k W_b(t)\right).
\end{aligned}
\]
Note that $U$ is periodic modulo $\ell_i$ and
$|U(t)|,|V(t)|\le 1$.

At the $i$th step, the interval of summation becomes
$J\cap(J-a_i\ell_i)$.
Iterating \eqref{eq:differencing} and using $H^{-2}\le H^{-1}$,
we obtain
\[
\begin{aligned}
 \left|\frac1B\sum_{t\in\SetI}
 V_{Q,r}(t)\overline{V_{Q',r'}(t)}\right|^{2^k}\ll_d \frac1H+
 \max_{\substack{\boldsymbol a\in[1,H]^k\cap\mathbb Z^k\\
 J\subseteq\SetI}}
 \left|\frac1B\sum_{t\in J}
 \Delta_{a_1\ell_1}\cdots\Delta_{a_k\ell_k}W(t)\right|,
\end{aligned}
\]
where the maximum over $J$ is taken over intervals of integers.

The function
$\Delta_{a_1\ell_1}\cdots\Delta_{a_k\ell_k}W(t)$
is periodic modulo $\ell$ and bounded by $1$ in absolute value.
Dividing $J$ into intervals of length $\ell$ and a remaining
interval of length less than $\ell$, we obtain from
Lemma~\ref{lem:complete} and \eqref{eq:scales} that
\[
\begin{aligned}
 \left|\frac1B\sum_{t\in J}
 \Delta_{a_1\ell_1}\cdots\Delta_{a_k\ell_k}W(t)\right|
 &\ll_d \frac1B\left(\frac{B}{\ell}\sqrt{\ell}+\ell\right)\\
 &\ll_d B^{-0.24}.
\end{aligned}
\]
Since $H=\floor{B^{1/10}}$, it follows that
\[
\begin{aligned}
 \left|\sum_{t\in\SetI}
 V_{Q,r}(t)\overline{V_{Q',r'}(t)}\right|
 &\ll_d B\left(\frac1H+B^{-0.24}\right)^{1/2^k}\\
 &\ll_d B^{1-\frac{1}{10\cdot2^k}}.
\end{aligned}
\]
Finally, since $k\le 2d(d-1)+3$, we have
\[
 \frac{1}{10\cdot2^k}
 \ge\frac{1}{10\cdot2^{2d(d-1)+3}}
 =\frac{1}{80\cdot4^{d(d-1)}}
 =16(d^2+d+2)\delta.
\]
Therefore, we complete the proof.
\end{proof}

Now, we are ready to prove Lemma~\ref{lem:fourier}.

\begin{proof}[Proof of Lemma~\ref{lem:fourier}]
Fix $(u,j)$ in \eqref{eq:class}.
Since $\rho(Q)\le d^{d(d-1)+2}$ and $aD\le Y$
by \eqref{eq:scales}, for each residue class $s$
modulo $aD$ with $(s,aD)=1$, we have
\[
 \sum_{Q\equiv s\pmod{aD}}\rho(Q)
 \ll_d 1+\frac{Y}{aD}\ll\frac{Y}{aD}.
\]
For $Q=Q'$, we use $|V_{Q,r}(t)|\le 1$.
For $Q\ne Q'$, we apply Lemma~\ref{lem:corr}.
Thus, we have
\[
 \left|\sum_{t\in\SetI}V_{Q,r}(t)
 \overline{V_{Q',r'}(t)}\right|
 \ll_d
 \begin{cases}
 B,& Q=Q',\\
 B^{1-16(d^2+d+2)\delta},& Q\ne Q'.
 \end{cases}
\]
Since $|A_s(t)|\le 1$, the Cauchy--Schwarz inequality gives
\[
\begin{aligned}
 \left|\sum_{t\in\SetI} A_s(t)
 \sum_{\substack{Q\equiv s\pmod{aD}\\r\in\calR(Q)}}
 V_{Q,r}(t)\right|^2
 &\ll B
 \sum_{\substack{Q\equiv s\pmod{aD}\\r\in\calR(Q)}}
 \sum_{\substack{Q'\equiv s\pmod{aD}\\r'\in\calR(Q')}}
 \left|\sum_{t\in\SetI}V_{Q,r}(t)
 \overline{V_{Q',r'}(t)}\right|\\
 &\ll_d B^2\frac{Y}{aD}
 +B^{2-16(d^2+d+2)\delta}
 \left(\frac{Y}{aD}\right)^2.
\end{aligned}
\]

Taking square roots and summing over the reduced residue
classes modulo $aD$, we obtain
\[
\begin{aligned}
 \sum_{\substack{s\bmod{aD}\\(s,aD)=1}}
 \left|\sum_{t\in\SetI}A_s(t)
 \sum_{\substack{Q\equiv s\pmod{aD}\\r\in\calR(Q)}}
 V_{Q,r}(t)\right|&\ll_d B\sqrt{aDY}+B^{1-8(d^2+d+2)\delta}Y\\
 &\quad\ll_F BY\left(B^{-1/4}
 +B^{-8(d^2+d+2)\delta}\right),
\end{aligned}
\]
where the last inequality follows from \eqref{eq:scales}.
Since there are $O_F(B^{d-1})$ pairs $(u,j)$ and
$4(d^2+d+2)\delta<1/4$, \eqref{eq:fourier} follows
from \eqref{eq:class}.
\end{proof}

\section{Proofs of Proposition~\ref{prop:mean} and Theorem~\ref{thm:main}}\label{sec:proof}

In this section we prove Proposition~\ref{prop:mean} using
Lemma~\ref{lem:fourier} and then deduce Theorem~\ref{thm:main}.

\begin{proof}[Proof of Proposition~\ref{prop:mean}]
Fix a rectangle as in Section~\ref{sec:mean} and restrict
the sums over $p,Q$ to this rectangle.
Since $\rho(pQ)\le d^{d(d-1)+3}$, we have
\[
 \sum_{p,Q}\rho(pQ)\ll_d B^dY.
\]
For any interval $J\subseteq[0,1)$, the Erd\H{o}s--Tur\'an
inequality \cite[Theorem~III]{ET} and Lemma~\ref{lem:fourier}
give
\[\begin{aligned}\left|
 \sum_{p,Q}\sum_{\substack{\nu\in\calR(pQ)\\
                            \nu/(pQ)\in J}}1
 -|J|\sum_{p,Q}\rho(pQ)
 \right|&\ll_d
 \frac{B^dY}{B^{4(d^2+d+2)\delta}}
 +\sum_{1\le h\le B^{4(d^2+d+2)\delta}}\frac1h
 \left|\sum_{p,Q}\sum_{\nu\in\calR(pQ)}
 \e\left(\frac{h\nu}{pQ}\right)\right|\\
 &\quad\ll_F B^{d-4(d^2+d+2)\delta}Y\log X\\
 &\quad\ll_F X^{1-6\delta}\log X.
\end{aligned}
\]
Since $pQ>2X$ for sufficiently large $X$ by \eqref{eq:size},
we have
\[
 \sum_{\substack{X<n\le 2X\\pQ\mid F(n)}}1
 =\sum_{\substack{\nu\in\calR(pQ)\\
 X/(pQ)<\nu/(pQ)\le 2X/(pQ)}}1.
\]
By the definition of the rectangle, we get
\[
 B^dY\le pQ<(1+1/\log X)^2B^dY.
\]
Hence, we obtain
\[
\begin{aligned}
 \left(\frac{X}{B^dY},
 \frac{2X}{(1+1/\log X)^2B^dY}\right]\subseteq
 \left(\frac{X}{pQ},\frac{2X}{pQ}\right]\subseteq
 \left(\frac{X}{(1+1/\log X)^2B^dY},
 \frac{2X}{B^dY}\right].
\end{aligned}
\]
Note that the first and third intervals both have length
\[
 \frac{X}{B^dY}\left(1+O\left(\frac1{\log X}\right)\right)
 =\frac{X}{pQ}\left(1+O\left(\frac1{\log X}\right)\right).
\]
From this, we obtain 
\[
\begin{aligned}
 \sum_{X<n\le 2X}\sum_{\substack{p,Q\\pQ\mid F(n)}}1
 =X\left(1+O\left(\frac1{\log X}\right)\right)
 \sum_{p,Q}\frac{\rho(pQ)}{pQ}+O_F\left(X^{1-6\delta}\log X\right).
\end{aligned}
\]
Note that The ranges of $p$ and $Q$ are each divided into
$O_d((\log X)^2)$ intervals.
Since the ranges of $p$ and $\ell$ are disjoint, we have
$\rho(pQ)=\rho(p)\rho(Q)$.
Summing over all rectangles, we obtain
\[
\begin{aligned}
 \sum_{X<n\le 2X}\sum_{\substack{p,Q\\pQ\mid F(n)}}1
 =X\left(1+O\left(\frac1{\log X}\right)\right)
 \sum_p\frac{\rho(p)}p\sum_Q\frac{\rho(Q)}Q
 +O_F\left(X^{1-6\delta}(\log X)^5\right).
\end{aligned}
\]

By Ford and Qian \cite[Lemma~2.1]{FQ}, there exist constants
$b_F\in\mathbb R$ and $c_F'>0$ such that
\begin{equation}\label{eq:fq}
 \sum_{\ell\le y}\frac{\rho(\ell)}{\ell}
 =\log\log y+b_F
 +O_F\!\left(\exp(-c_F'\sqrt{\log y})\right),
\end{equation}
where $\ell$ runs over primes.
Hence, for $p$ and $\ell$ in the ranges of Proposition~\ref{prop:mean}, we have
\[ \sum_p\frac{\rho(p)}p=\log\frac{1+2\delta}{1+\delta}+o_F(1)\]
and 
\[ \sum_\ell\frac{\rho(\ell)}{\ell}=\log\frac{1+2\delta}{1+\delta}+o_F(1).\]

Since $Q$ is a product of $d(d-1)+2$ distinct primes,
its prime factors can be ordered in $(d(d-1)+2)!$ ways.
Thus, we have 
\[
\begin{aligned}
 0&\le
 \left(\sum_\ell\frac{\rho(\ell)}{\ell}\right)^{d(d-1)+2}
 -(d(d-1)+2)!\sum_Q\frac{\rho(Q)}{Q}\\
 &\le\binom{d(d-1)+2}{2}
 \left(\sum_\ell\frac{\rho(\ell)^2}{\ell^2}\right)
 \left(\sum_\ell\frac{\rho(\ell)}{\ell}\right)^{d(d-1)}\\
 &\ll_d\sum_{n\ge X^{\frac{1+\delta}{d^2+d+2}}}\frac1{n^2}
 \ll X^{-\frac{1+\delta}{d^2+d+2}}.
\end{aligned}
\]
Hence, we obtain
\[
\begin{aligned}
 \sum_Q\frac{\rho(Q)}Q
 &=\frac{1}{(d(d-1)+2)!}
 \left(\sum_\ell\frac{\rho(\ell)}{\ell}\right)^{d(d-1)+2}
 +o_F(1)\\
 &=\frac{1}{(d(d-1)+2)!}
 \left(\log\frac{1+2\delta}{1+\delta}\right)^{d(d-1)+2}
 +o_F(1).
\end{aligned}
\]
Therefore, we complete the proof of Proposition~\ref{prop:mean}.
\end{proof}

Now, we are ready to prove Theorem~\ref{thm:main}.

\begin{proof}[Proof of Theorem~\ref{thm:main}]
For all sufficiently large $X$ and all integers $n$ with
$X<n\le 2X$, we have
\[
 \frac{\log X}{d^2+d+2}\,
 \#\{\ell>X^{1/(d^2+d+2)}:\ell\text{ prime},\ \ell\mid F(n)\}
 \le \log|F(n)|\le(d+1)\log X.
\]
Since $pQ$ is square-free and $p$ is its largest prime factor,
each subset of the above set of primes determines at most
one pair $(p,Q)$.
Thus, we have
\[
 \sum_{\substack{p,Q\\pQ\mid F(n)}}1
 \le 2^{(d^2+d+2)(d+1)}.
\]
Recall that 
\begin{equation}\label{eq:gamma}
 \ep_d:=\frac{1}{8(d-1)(d(d-1)+2)!\,2^{(d^2+d+2)(d+1)}}
 \left(\log\frac{1+2\delta}{1+\delta}\right)^{d(d-1)+3}.
\end{equation}
Then, by Proposition~\ref{prop:mean}, we have
\[
 \begin{aligned}
 \frac1X\#\{X<n\le2X:pQ\mid F(n)\text{ for some admissible }(p,Q)\}
 &\ge 8(d-1)\ep_d+o_F(1)
 \end{aligned}
\]
for all sufficiently large $X$.
Choose a constant $C_F>1$ such that
\[
 |F(n)|<(C_FX)^d
\]
for all $X<n\le 2X$.
Let
\[
 L(n)=\sum_{\substack{\ell\le C_FX,\ k\ge1\\
                      \ell^k\mid F(n)}}\log\ell,
\]
where $\ell$ runs over primes.
By \eqref{eq:fq} and partial summation, we obtain
\[
\begin{aligned}
 \sum_{\ell\le y}\frac{\rho(\ell)\log\ell}{\ell}
 &=(\log y)\sum_{\ell\le y}\frac{\rho(\ell)}{\ell}
 -\int_2^y\left(\sum_{\ell\le t}
 \frac{\rho(\ell)}{\ell}\right)\frac{dt}{t}\\
 &=\log y+O_F(1).
\end{aligned}
\]
Since $\rho(\ell^k)\ll_F 1$ by \cite[(2.1)]{FQ}, we have
\[
\begin{aligned}
 \sum_{X<n\le 2X}L(n)
 &=\sum_{\ell\le C_FX}
 \sum_{\substack{k\ge1\\\ell^k\le(C_FX)^d}}
 \left(\frac{X\rho(\ell^k)}{\ell^k}
 +O_F(1)\right)\log\ell\\
 &=X\sum_{\ell\le C_FX}\frac{\rho(\ell)\log\ell}{\ell}
 +O_F\left(X\sum_\ell\sum_{k\ge2}
 \frac{\log\ell}{\ell^k}
 +\pi(C_FX)\log X\right)\\
 &=X\log X+O_F(X).
\end{aligned}
\]

Since $|F(n)|<(C_FX)^d$, the number of prime factors of
$F(n)$ exceeding $C_FX$, counted with multiplicity,
is at most $d-1$.
Let $\mathcal A$ be the set of integers $X<n\le 2X$ for which
$pQ\mid F(n)$ for some $p,Q$ as in Proposition~\ref{prop:mean}.
For $n\in\mathcal A$, we have
\[
 L(n)\ge\log(pQ)\ge(1+\delta)\log X
\]
and
\[
 \frac{|F(n)|}{pQ}
 \le\frac{(C_FX)^d}{X^{1+\delta}}
 <(C_FX)^{d-1}
\]
for sufficiently large $X$.
Thus, for $n\in\mathcal A$, the number of such prime
factors is at most $d-2$.

Let
\[
 \mathcal B=\{X<n\le 2X:\PP(F(n))>n^{1+\ep_d}\}.
\]
For $n\notin\mathcal B$ with $X<n\le 2X$, we have
\[
\begin{aligned}
 L(n)
 &=\log|F(n)|
 -\sum_{\substack{\ell>C_FX,\ k\ge1\\
                   \ell^k\mid F(n)}}\log\ell\\
 &\ge d\log X
 -(d-1-\mathbf{1}_{\mathcal A}(n))
 (1+\ep_d)\log(2X)-O_F(1)\\
 &\ge\left(1-(d-1)\ep_d
 +\mathbf{1}_{\mathcal A}(n)\right)\log X-O_F(1).
\end{aligned}
\]
For $n\in\mathcal B$, we have
\[
 L(n)\ge\mathbf{1}_{\mathcal A}(n)\log X.
\]
Summing over $X<n\le 2X$, we obtain
\[
\begin{aligned}
 X\log X+O_F(X)
 &=\sum_{X<n\le 2X}L(n)\\
 &\ge\left((1-(d-1)\ep_d)(X-\#\mathcal B)
 +\#\mathcal A\right)\log X-O_F(X)\\
 &\ge\left((1-(d-1)\ep_d)X
 -\#\mathcal B+\#\mathcal A\right)\log X-O_F(X).
\end{aligned}
\]
Consequently, we have
\[
\begin{aligned}
 \#\mathcal B
 &\ge\#\mathcal A-(d-1)\ep_d X
 -O_F\left(\frac{X}{\log X}\right)\\
 &\ge\left(7(d-1)\ep_d+o_F(1)\right)X
 \gg_d X.
\end{aligned}
\]
This completes the proof of Theorem~\ref{thm:main}.
\end{proof}

\end{document}